\documentclass[11pt,reqno]{amsart}
\usepackage[letterpaper, total={6in, 8in}, left=1.25in, top=1.5in]{geometry}
\usepackage{amsmath}
\usepackage{amsfonts}
\usepackage{amssymb}
\usepackage{graphicx}
\usepackage{color}
\usepackage{hyperref}
\numberwithin{equation}{section}
\newtheorem{theorem}{Theorem}[section]
\newtheorem{proposition}[theorem]{Proposition}
\newtheorem{lemma}[theorem]{Lemma}
\newtheorem{corollary}[theorem]{Corollary}
\newtheorem{remark}[theorem]{Remark}

\newcommand{\R}{\mathbb R}
\newcommand{\Sn}{\mathbb S}
\newcommand{\B}{\mathbb B}
\newcommand{\Om}{\Omega}
\newcommand{\Op}{\Omega^+}
\newcommand{\HH}{H_{\Omega}}
\newcommand{\Hp}{H_{\Omega^+}}
\newcommand{\Bt}{\mathcal B_t}
\newcommand{\ip}[2]{\langle #1,#2\rangle}
\newcommand{\wh}[1]{\widehat{#1}}
\newcommand{\dd}{\,d}
\newcommand{\eps}{\varepsilon}
\newcommand{\vp}{\varphi}

\newcommand{\rad}{\mathcal R}
\DeclareMathOperator{\tr}{tr}
\DeclareMathOperator{\diam}{diam}
\DeclareMathOperator{\Int}{int}
\DeclareMathOperator{\supp}{supp}

\begin{document}
\title[Log-concavity of the Dirichlet heat kernel]
{Log-concavity of the Dirichlet heat kernel on convex domains of the sphere}

\author{Weixuan Tang}
\address{School of Mathematical Sciences, Fudan University,
200433, Shanghai, China}
\email{24110180046@m.fudan.edu.cn}

\author{Kui Wang} 
\address{School of Mathematical Sciences, Soochow University, Suzhou, 215006, China}
\email{kuiwang@suda.edu.cn}

\subjclass[2020]{35K08, 58J35, 35B50, 53C21}
\keywords{Dirichlet heat kernel, log-concavity,  sphere, maximum principle}

\begin{abstract}
We study the log-concavity of the Dirichlet heat kernel on convex domains
of the unit sphere $\Sn^n$, $n\geq 2$. We prove that the Dirichlet heat kernel is log-concave for every pole and every positive time if and only if the diameter of the domain is at most $\pi/2$. The proof relies on a degenerate parabolic equation on the unit ball and a comparison with the Dirichlet heat kernel in dimension $n+2$. Moreover, we derive a Hessian estimate and a two-point gradient estimate for the logarithm of the Dirichlet heat kernel. Our two-point estimate provides a spherical analogue of Ni's estimate for the Dirichlet heat kernel on convex domains in Euclidean space \cite{Ni13}.
\end{abstract}

\maketitle

\section{Introduction}\label{sec:intro}

Let $G$ be a bounded convex domain in $\R^n$ and let $H_G$ be its
Dirichlet heat kernel. In their classical paper \cite{BL76}, Brascamp
and Lieb proved that for every $z\in G$ and $t>0$,
\begin{align*}
\overline{\nabla}_x^2\log H_G(z,x,t)\leq 0\qquad\text{in }G.
\end{align*}
The same conclusion holds for the Schr\"odinger operator with a convex potential. Throughout this paper we denote by $\overline{\nabla}$ and $\nabla$ the Levi-Civita connections of the Euclidean space and the sphere, respectively.
Using the two-point method of Andrews and Clutterbuck
\cite{AC11}, Ni \cite[Theorem~4.1]{Ni13} obtained an improved
log-concavity estimate by comparing the logarithmic gradients at two
points with the logarithmic derivative of the heat kernel on an interval.
Sun and the second named author \cite[Theorem~3]{SW25} obtained an analogous estimate
for the Ornstein--Uhlenbeck operator on strictly convex domains in Gaussian space.  For related results on log-concavity for the
Ornstein--Uhlenbeck operator, see also \cite{CQS2026-2, QSW27}.

In this paper, we consider a convex domain $\Om$ in the unit sphere
$(\Sn^n,g)$, $n\geq 2$. For $z\in\Om$, let $\HH(z,x,t)$ be the
Dirichlet heat kernel of $\Om$, i.e.,
\begin{equation}\label{eq:heat}
 \begin{cases}
 \partial_t\HH(z,x,t)=\Delta_x\HH(z,x,t)
     &\text{in }\Om\times(0,\infty),\\
 \HH(z,x,t)=0 &\text{on }\partial\Om\times(0,\infty),\\
 \HH(z,\cdot,t)\longrightarrow\delta_z &\text{as }t\downarrow 0.
 \end{cases}
\end{equation}
Throughout the paper, heat kernels are taken with respect to
Riemannian volume. We say that $\Om$ is convex if the shorter great
circle arc joining any two nonantipodal points of $\Om$ lies in $\Om$.
We allow $\Om=\Sn^n$ and impose no regularity assumption on
$\partial\Om$. A positive function is log-concave if its logarithm
is concave along geodesics.

On the sphere, Lee and Wang \cite{LW87} proved the log-concavity of the
first Dirichlet eigenfunction. Seto, Wang, and Wei \cite{SWW19} established
an improved log-concavity estimate on strictly convex domains of diameter
at most $\pi/2$. He, Wei and Zhang \cite{HW20} extended this estimate to strictly
convex domains of diameter less than $\pi$. For the Dirichlet heat
equation, Ishige, Salani, and Takatsu \cite{IST22} obtained concavity
results for radial initial data on geodesic balls. On the other hand,
Ishige, Takatsu, and Tokunaga \cite{ITT25} showed that the Dirichlet heat
flow need not preserve log-concavity on manifolds with nonzero sectional
curvature.

It is natural to ask for which $z\in\Om$ the function
$\HH(z,\cdot,t)$ is log-concave for every $t>0$.
To see the restriction on the pole, set $r=d(z,x)$,
where $0<r<\pi$. A direct computation on $\Sn^n$ gives
\begin{equation}\label{eq:dist}
 \frac12\nabla^2 r^2
 =dr\otimes dr+r\cot r\,(g-dr\otimes dr).
\end{equation}
Since $-4t\log\HH(z,x,t)$ converges to $r^2$ as $t\to 0$
(see \cite{NS26}), log-concavity for all $t>0$ implies that $r^2$ is locally convex.
In view of \eqref{eq:dist}, this is impossible if $r>\pi/2$.
Our first result shows that the resulting hemisphere condition is
also sufficient.

\begin{theorem}\label{thm:criterion}
Let $\Om$ be a convex domain in $\Sn^n$, $n\geq 2$, and let $z\in\Om$.
Then $\HH(z,\cdot,t)$ is log-concave in $\Om$ for every $t>0$ if and
only if $\Om\subseteq B_{\pi/2}(z)$. In this case,
\begin{align*}
 \nabla_x^2\log\HH(z,x,t)<0\qquad\text{for all }x\in\Om,\quad t>0.
\end{align*}
In particular, $\HH(z,\cdot,t)$ is log-concave for every $z\in\Om$ and
every $t>0$ if and only if $\diam\Om\leq\pi/2$.
\end{theorem}

\begin{remark}\label{rem:ball}
Let $\Om=B_R(o)$ with $0<R\leq\pi/2$.
Since $\sup_{x\in\Om}d(z,x)=R+d(o,z)$,
Theorem~\ref{thm:criterion} implies that
$\HH(z,\cdot,t)$ is log-concave for every $t>0$
if and only if
\begin{align*}
 d(o,z)\leq\frac{\pi}{2}-R.
\end{align*}
In particular, this holds for every pole if and
only if $R\leq\pi/4$.
When $R=\pi/2$, the center is the only such pole.
\end{remark}

We next establish a quantitative Hessian estimate
for the Dirichlet heat kernel.
To motivate our comparison, we first recall a
recurrence formula for the heat kernel on the sphere. Denote by $K_m(\xi,t)$ the heat kernel of $\Sn^m$,
where $\xi$ is the inner product of its two arguments. By the recurrence
formula in \cite[(1)]{NSS19},
\begin{equation}\label{eq:recurrence}
 \partial_\xi K_n(\xi,t)=2\pi e^{-nt}K_{n+2}(\xi,t).
\end{equation}
Since $\nabla^2\xi=-\xi g$ for $\xi=\ip{x}{z}$, we have, for any
unit $v\in T_x\Sn^n$ with $v\perp z$,
\begin{equation}\label{eq:free}
 \nabla_x^2\log K_n(\xi,t)(v,v)
 =-\xi\frac{\partial_\xi K_n(\xi,t)}{K_n(\xi,t)}
 =-2\pi e^{-nt}\xi\frac{K_{n+2}(\xi,t)}{K_n(\xi,t)}.
\end{equation}

For a convex domain $\Om\subseteq\Sn^n$, let $C$ be the closed cone
generated by $\Om$ in $\R^{n+1}$. Set
\begin{equation}\label{eq:lift}
 \Op=\{(y,\eta)\in\Sn^{n+2}\subset\R^{n+1}\times\R^2:
                         y\in\Int C\},\qquad \wh x=(x,0,0).
\end{equation}
Then $\Op$ is convex and its intersection with the equatorial sphere
$\Sn^n\times\{0\}$ is $\Om\times\{0\}$. Motivated by \eqref{eq:free}, we set
\begin{equation}\label{eq:coef}
 \Bt(z,x)=2\pi e^{-nt}\cos d(z,x)\,
          \frac{\Hp(\wh z,\wh x,t)}{\HH(z,x,t)}.
\end{equation}
We have the following comparison theorem.

\begin{theorem}\label{thm:comparison}
Let $\Om$ be a convex domain in $\Sn^n$, $n\geq 2$. Fix $z\in\Om$ and
$t>0$, and set $f(x)=\log\HH(z,x,t)$. Then for all $x,y\in\Om$,
\begin{equation}\label{eq:support}
 f(y)\leq f(x)+\ip{\nabla f(x)}{y}
                   -(1-\ip{x}{y})\Bt(z,x)
\end{equation}
and, as an inequality of quadratic forms,
\begin{equation}\label{eq:hessian}
 \nabla^2 f(x)\leq-\Bt(z,x)g_x.
\end{equation}
If $\Om\ne\Sn^n$, then \eqref{eq:support} is strict for $x\ne y$
and \eqref{eq:hessian} is strict at every $x\in\Om$.
\end{theorem}

Here we identify $T_x\Sn^n$ with $x^\perp$ in $\R^{n+1}$.
By \eqref{eq:coef}, $\Bt(z,x)>0$ whenever $d(z,x)<\pi/2$.
If $d(z,x)=\pi/2$ and $\Om\ne\Sn^n$, the strict inequality in
\eqref{eq:hessian} still gives $\nabla^2 f(x)<0$.
We show in Section~\ref{sec:proofs} that the factor $2\pi$ in
\eqref{eq:coef} is sharp even for smooth strictly convex domains of
diameter less than $\pi/2$.

As a consequence of Theorem~\ref{thm:comparison}, we obtain the following spherical analogue of
Ni's two-point gradient estimate \cite[Theorem~4.1]{Ni13}.

\begin{corollary}\label{cor:two}
Let $f$ be as in Theorem~\ref{thm:comparison} and let
$\gamma:[-s,s]\to\Om$ be a unit-speed minimizing geodesic joining
$p=\gamma(-s)$ to $q=\gamma(s)$, where $0<2s<\pi$. Then
\begin{align}\label{eq:twopoint}
\ip{\nabla f(q)}{\dot\gamma(s)}-\ip{\nabla f(p)}{\dot\gamma(-s)}\leq-\tan s\,\big(\Bt(z,p)+\Bt(z,q)\big).
\end{align}
The inequality is strict if $\Om\ne\Sn^n$.
\end{corollary}

As an application of our method, we consider the solution of the Dirichlet heat equation with constant initial value one, given by
\begin{equation}\label{eq:survival}
 S(x,t)=\int_\Om\HH(z,x,t)\dd V_n(z).
\end{equation}
Although the Dirichlet heat flow on the sphere does not preserve log-concavity in general
\cite{ITT25}, we have the following result.

\begin{theorem}\label{thm:survive}
Let $\Om$ be a proper convex domain in $\Sn^n$.
Then
\begin{equation}
 \nabla_x^2\log S(x,t)<0
 \qquad\text{for all }x\in\Om,\ t>0.
\end{equation}
\end{theorem}

We briefly describe the main idea of the proof.
Ni's argument \cite{Ni13} relies on the identity
\begin{align*}
 \overline{\nabla}_x^2\log H_{\R^n}(z,x,t)
 =-\frac{1}{2t}I,
\end{align*}
where $I$ denotes the identity matrix. This identity leads to a cancellation in the application
of the two-point maximum principle.
On the sphere, however, the logarithmic Hessian
of the heat kernel depends on the distance from
the pole and may even change sign, as seen
from \eqref{eq:free}.
Thus Ni's argument does not apply directly.

Our approach is to extend the heat equation on
$\Sn^n$ to a degenerate parabolic equation on the
closed unit ball $\overline\B$ in $\R^{n+1}$.
For a smooth function $F$ on $\overline\B$ and
its restriction $f$ to $\Sn^n$, we have
\begin{equation}\label{eq:normal}
 \nabla^2 f(x)(v,v)
 =\overline{\nabla}^2F(x)(v,v)-\partial_\nu F(x)|v|^2,
 \qquad v\in T_x\Sn^n,
\end{equation}
where $\nu=x$ is the outer unit normal to
$\partial\B$.

We first show that the extended equation preserves
Euclidean log-concavity.
By \eqref{eq:normal}, it then suffices to obtain
a lower bound for the normal derivative of the
logarithm of the extended solution.
The key observation is that the directional
derivatives satisfy a related parabolic equation
associated with the Laplacian on $\Sn^{n+2}$.
This allows us to estimate the normal derivative
 in terms of the Dirichlet heat kernel of $\Op$.

The paper is organized as follows. In Section~\ref{sec:prelim}, we study
log-concavity on the ball and the approximation of the Dirichlet heat
flow. In Section~\ref{sec:derivative}, we estimate
the normal derivative of the logarithm of
the extended solution. In Section~\ref{sec:proofs}, we prove the main results and
discuss sharpness.

\section{Preliminaries}\label{sec:prelim}
In this section, we establish the preservation of
log-concavity for a degenerate parabolic equation
on the unit ball and explain how its solutions
approximate the Dirichlet heat flow on spherical
convex domains.
\subsection{A degenerate parabolic equation on the unit ball}
Set $A(x)=I-xx^{\mathsf T}$ and $\rad=x\cdot \overline{\nabla}$.
For a real parameter $b\geq n$, we consider the operator
\begin{equation}\label{eq:op}
 L_b=\tr(A\overline{\nabla}^2)-b\rad
 =\Delta_{\R^{n+1}}-\rad^2-(b-1)\rad,
\end{equation}
where $\overline{\nabla}$ denote the Euclidean gradients.
For related results on Jacobi semigroups
and projections of the spherical Laplacian,
see \cite{Bak96,MMU18}.
Writing the Euclidean Laplacian in polar coordinates, we obtain
\begin{equation}\label{eq:trace}
 L_bU=\Delta_{\Sn^n}(U|_{\Sn^n})-(b-n)\partial_\nu U
                 \qquad\text{on }\partial\B.
\end{equation}
Moreover, since $\partial_i\rad=(\rad+1)\partial_i$, we have
\begin{equation}\label{eq:commute}
 \partial^\alpha L_b
 =\big(L_{b+2j}-j(j+b-1)\big)\partial^\alpha,\qquad j=|\alpha|.
\end{equation}
In particular, taking $b=n$ and $j=1$ gives
\begin{equation}\label{eq:firstcomm}
 \partial_w L_n=(L_{n+2}-n)\partial_w
\end{equation}
for every constant vector $w\in\R^{n+1}$.

Since $L_b$ degenerates on $\partial\B$, we first establish the well-posedness of the initial value problem without prescribing any boundary condition.

\begin{lemma}\label{lem:ball}
Let $b\geq n$ and $W,U_0\in C^\infty(\overline\B)$
with $W\geq0$. Then the initial value problem
\begin{equation}\label{eq:ball}
 \begin{cases}
 U_t=L_bU-WU
 &\text{on }\overline\B\times(0,\infty),\\
 U(\cdot,0)=U_0
 &\text{on }\overline\B
 \end{cases}
\end{equation}
admits a unique solution
$U\in C^\infty(\overline\B\times[0,\infty))$.
Moreover, the following comparison principle holds.
For any $T>0$, let
$U_1,U_2\in C^{2,1}(\overline\B\times[0,T])$
satisfy
\begin{align*}
 (\partial_t-L_b+W)U_1
 \leq(\partial_t-L_b+W)U_2
 \qquad\text{on }\overline\B\times(0,T].
\end{align*}
If $U_1(\cdot,0)\leq U_2(\cdot,0)$ on $\overline\B$,
then $U_1\leq U_2$ on $\overline\B\times[0,T]$.
\end{lemma}

\begin{proof}
If $u\in C^2(\overline\B)$ attains its maximum
at $x\in\overline\B$, then $L_bu(x)\leq0$.
Indeed, this is clear for $x\in\B$ since $A(x)$
is positive definite. If $x\in\partial\B$, then
$\partial_\nu u(x)\geq0$ and
$\Delta_{\Sn^n}(u|_{\Sn^n})(x)\leq0$.
The assertion follows from \eqref{eq:trace}
and $b\geq n$.

Let $U_1$ and $U_2$ satisfy the assumptions
of the comparison principle.
For $\eps>0$, set
$h=U_1-U_2-\eps e^t$. Then
\begin{align*}
 (\partial_t-L_b+W)h
 \leq-\eps e^t(1+W)<0.
\end{align*}
Since $h(\cdot,0)<0$, if $h$ reaches zero for the first
time at $(x_0,t_0)\in\overline\B\times(0,T]$, we have
\begin{align*}
 h_t(x_0,t_0)\geq0,\qquad
 L_bh(x_0,t_0)\leq0,\qquad h(x_0,t_0)=0,
\end{align*}
which gives a contradiction. Letting $\eps\downarrow0$,
we obtain $U_1\leq U_2$ on $\overline\B\times[0,T]$.
This proves the comparison principle and hence uniqueness.

If $U_0>0$, then
$e^{-t\|W\|_\infty}\min_{\overline\B}U_0$
is a subsolution of \eqref{eq:ball} with initial
value bounded above by $U_0$.
By the comparison principle,
\begin{align*}
 U(\cdot,t)\geq e^{-t\|W\|_\infty}
 \min_{\overline\B}U_0>0.
\end{align*}

For existence, first suppose that $W=0$. Since $L_b$ leaves the space
of polynomials of degree at most $d$ invariant for every $d$, we may
define $P_t^b=\exp(tL_b)$ on polynomials. By \eqref{eq:commute} and
comparison for $L_{b+2j}$,
\begin{align*}
 \partial^\alpha P_t^bp
    &=e^{-j(j+b-1)t}P_t^{b+2j}\partial^\alpha p,\\
 \|\partial^\alpha P_t^bp\|_\infty
    &\leq e^{-j(j+b-1)t}\|\partial^\alpha p\|_\infty .
\end{align*}
By the density of polynomials in $C^m(\overline\B)$, $P_t^b$ extends to a strongly continuous contraction semigroup on $C^m(\overline\B)$ for every nonnegative integer $m$. By approximation in $C^{m+2}(\overline\B)$, we obtain
\[
 P_t^bu-u=\int_0^t P_s^bL_bu\dd s,\qquad
 L_bP_t^bu=P_t^bL_bu
\]
in $C^m(\overline\B)$ for $u\in C^{m+2}(\overline\B)$.

For general $W$, multiplication by $W$ is bounded on each
$C^m(\overline\B)$. Hence successive approximation in
\begin{align*}
 U(t)=P_t^bU_0-\int_0^t P_{t-s}^b\big(WU(s)\big)\dd s
\end{align*}
converges in $C([0,T],C^m(\overline\B))$ for every $m$ and $T>0$.
Using the preceding identities with two additional spatial derivatives,
we can differentiate this equation in time to obtain \eqref{eq:ball}.
Repeated differentiation gives the asserted smoothness.
\end{proof}

\subsection{Preservation of log-concavity}

In this subsection, we show that \eqref{eq:ball}
preserves Euclidean log-concavity when the potential
$W$ is convex.
For related results on uniformly elliptic Dirichlet
problems, see \cite[Section~6]{IST24}.
Although $L_b$ degenerates on $\partial\B$,
\eqref{eq:trace} allows us to apply the maximum
principle on the entire closed ball.

\begin{proposition}\label{prop:log}
Under the assumptions of Lemma~\ref{lem:ball}, suppose that $W$ is
convex and $U_0$ is positive and log-concave on $\overline\B$.
Then $U(\cdot,t)$ is log-concave on $\overline\B$ for every $t>0$.
\end{proposition}

\begin{proof}
Set $F=\log U$. By \eqref{eq:ball}, we have
\begin{align*}
 F_t=L_bF+|\overline{\nabla}F|^2-(\rad F)^2-W.
\end{align*}
For any constant unit vector $v\in\R^{n+1}$,
it follows from \eqref{eq:commute} that
\begin{align*}
 \partial_{vv}L_bF
 =L_{b+4}\partial_{vv}F
 -2(b+1)\partial_{vv}F.
\end{align*}
Since
\begin{align*}
 \partial_{vv}(\rad F)
 =\rad(\partial_{vv}F)+2\partial_{vv}F,
\end{align*}
differentiating the equation for $F$ twice
in the direction $v$, we obtain
\begin{align}\label{eq:evolve}
\begin{split}
 &(\partial_t-L_{b+4}-2A\overline{\nabla}F\cdot \overline{\nabla})
 \partial_{vv}F\\
 =\quad&-\big(2(b+1)+4\rad F\big)
 \partial_{vv}F+2|\overline{\nabla}^2Fv|^2-2\big(\partial_v(\rad F)\big)^2
 -\partial_{vv}W.
\end{split}
\end{align}

Fix $T>0$ and choose
\begin{align*}
 K>2+4\sup_{\overline\B\times[0,T]}|\rad F|.
\end{align*}
Let $\eta(t)=\eps e^{Kt}$, where $\eps>0$
is sufficiently small so that $\eta(T)\leq1$.
We claim that
\begin{align*}
 \overline{\nabla}^2F-\eta I<0
 \qquad\text{on }\overline\B\times[0,T].
\end{align*}
Since $U_0$ is log-concave, the assertion
holds at $t=0$.

Suppose otherwise. Let $t_0>0$ be the first
time at which the largest eigenvalue of $\overline{\nabla}^2F$
reaches $\eta(t_0)$ at some
$x_0\in\overline\B$.
Choose a corresponding unit eigenvector $v$
and extend it as a constant vector.
Then at $(x_0,t_0)$, we have
\begin{align*}
 \overline{\nabla}^2Fv=\eta v,\qquad
 \partial_{vv}F=\eta,\qquad
 \partial_t\partial_{vv}F\geq K\eta.
\end{align*}

Moreover, $\partial_{vv}F(\cdot,t_0)$ attains
its maximum at $x_0$.
By the same argument as in the proof of
Lemma~\ref{lem:ball}, we have
\begin{align*}
 L_{b+4}\partial_{vv}F\leq0.
\end{align*}
We also have
\begin{align*}
 A\overline{\nabla}F\cdot \overline{\nabla}(\partial_{vv}F)=0,
\end{align*}
since $\overline{\nabla}(\partial_{vv}F)=0$ if $x_0\in\B$,
while $A\overline{\nabla}F$ is tangent to $\partial\B$
if $x_0\in\partial\B$.

Evaluating \eqref{eq:evolve} at $(x_0,t_0)$
and using the convexity of $W$, we obtain
\begin{align*}
 K\eta
 \leq 4|\rad F|\eta+2\eta^2
 \leq\left(
 4\sup_{\overline\B\times[0,T]}|\rad F|+2
 \right)\eta,
\end{align*}
which contradicts the choice of $K$.
Letting $\eps\to0$, we conclude that
$$\overline{\nabla}^2F\leq0$$ on $\overline\B\times[0,T]$.
\end{proof}

\subsection{Approximation of the Dirichlet heat flow}

To impose the Dirichlet boundary condition,
we approximate the heat flow on a convex domain
by heat equations on the whole sphere with
potentials tending to infinity outside the domain. Let $G$ be a convex domain in $\Sn^m$. Its closed cone
\begin{align*}
 C_G=\overline{\{rx:r>0,\ x\in G\}}
\end{align*}
is convex and satisfies $G=\Sn^m\cap\Int C_G$ and
$\overline G=\Sn^m\cap C_G$. Indeed, if $G$ contains a pair of antipodal
points, then $G=\Sn^m$ by convexity and openness,
and the assertion is immediate.

Otherwise, normalizing a positive linear
combination of two points of $G$ gives a point
on the shorter arc joining them.
Hence $\{rx:r>0,\ x\in G\}$ is an open convex
cone and coincides with the interior of its
closure.
In particular, taking the cone $C\times\R^2$ in \eqref{eq:lift}
gives the asserted properties of $\Op$.

We shall use the following approximation for both $\Om$ and $\Op$.
Note that $\partial\Op$ may be singular
even when $\partial\Om$ is smooth.

\begin{lemma}\label{lem:killing}
Let $G\subseteq\Sn^m$ be a convex domain and let
$V_G\in C^\infty(\Sn^m)$ be nonnegative with $V_G^{-1}(0)=\overline G$.
For $M>0$ and $v_0\in C^\infty(\Sn^m)$, let $v_M$ solve
\begin{align*}
 \partial_t v_M=\Delta_{\Sn^m}v_M-MV_Gv_M,\qquad v_M(\cdot,0)=v_0.
\end{align*}
Then, as $M\to\infty$,
\begin{align*}
 v_M(x,t)\longrightarrow\int_G H_G(y,x,t)v_0(y)\dd V_m(y)
 \qquad\text{in }C^\infty_{\rm loc}(G\times(0,\infty)).
\end{align*}
\end{lemma}

\begin{proof}
We may assume that $G\neq\Sn^m$. Fix $T>0$.
Multiplying the equation by $v_M$ and integrating
by parts, we obtain
\begin{align*}
 \frac12\frac{d}{dt}\int_{\Sn^m}v_M^2\dd V_m
 +\int_{\Sn^m}|\nabla v_M|^2\dd V_m
 +M\int_{\Sn^m}V_Gv_M^2\dd V_m=0.
\end{align*}
Integrating over $(0,T)$ gives
\begin{align*}
 \int_0^T\int_{\Sn^m}
 \left(|\nabla v_M|^2+MV_Gv_M^2\right)
 \dd V_m\dd t
 \leq\frac12\int_{\Sn^m}v_0^2\dd V_m.
\end{align*}
Moreover, since $V_G\geq0$, the maximum principle
gives $\|v_M\|_\infty\leq\|v_0\|_\infty$.
Together with the preceding energy estimate,
this implies that $\{v_M\}$ is uniformly bounded
in $L^2(0,T;H^1(\Sn^m))$.
Hence, by weak compactness, up to a subsequence,
\begin{align*}
 v_M\rightharpoonup v
 \quad\text{in }L^2(0,T;H^1(\Sn^m)).
\end{align*}
Since
\begin{align*}
 \int_0^T\int_{\Sn^m}V_Gv_M^2\dd V_m\dd t
 \leq\frac1{2M}\int_{\Sn^m}v_0^2\dd V_m\to0,
\end{align*}
the weak lower semicontinuity of the $L^2$ norm
implies that $v=0$ almost everywhere on
$(\Sn^m\setminus\overline G)\times(0,T)$.
Since $G$ is convex and hence has Lipschitz
boundary, it follows from the trace theorem that
$v|_G\in L^2(0,T;H_0^1(G))$.

For any $\varphi\in C_c^\infty(G\times[0,T))$,
using $V_G=0$ in $G$ and passing to the limit
in the weak formulation, we obtain
\begin{align*}
 \int_0^T\int_G
 \left(-v\partial_t\varphi
 +\ip{\nabla v}{\nabla\varphi}\right)
 \dd V_m\dd t
 =\int_G v_0(x)\varphi(x,0)\dd V_m.
\end{align*}
Thus $v$ is the unique weak solution of the
Dirichlet heat equation on $G$ with initial
value $v_0$. Consequently,
\begin{align*}
 v(x,t)=\int_G H_G(y,x,t)v_0(y)\dd V_m(y).
\end{align*}

Since $v_M$ satisfies the heat equation in
$G\times(0,T)$ and is uniformly bounded,
interior parabolic estimates and uniqueness
of the limit yield the convergence of the whole
family in $C^\infty_{\rm loc}(G\times(0,T))$.
The conclusion follows since $T>0$ is arbitrary.
\end{proof}

\section{The normal derivative estimate}\label{sec:derivative}

The purpose of this section is to establish the lower bound for the normal derivative in
Proposition~\ref{prop:normal}. In view of \eqref{eq:normal}, this estimate, together with Proposition~\ref{prop:log},
will imply Theorem~\ref{thm:comparison}.

We first construct a family of solutions whose
restrictions to $\Sn^n$ approximate the Dirichlet
heat kernel. We then use the commutation formula
\eqref{eq:firstcomm} to compare their directional
derivatives with solutions in dimension $n+2$.

\subsection{The potential and the initial value}

We first construct a smooth convex potential
which will be used to approximate the Dirichlet
heat flow on $\Om$ and $\Op$.

Let $C=C_\Om$ be the closed cone generated by
$\Om$ and let
\begin{align*}
 C^*=\{a\in\R^{n+1}:\ip{a}{w}\geq0
 \text{ for all }w\in C\}
\end{align*}
be its dual cone.

\begin{lemma}\label{lem:potential}
There exists a nonnegative smooth convex function
$V:\R^{n+1}\to\R$ satisfying
\begin{equation}\label{eq:V}
 V^{-1}(0)=C,\qquad
 \partial_wV\leq0\quad\text{for all }w\in C.
\end{equation}
\end{lemma}

\begin{proof}
If $C=\R^{n+1}$, we take $V\equiv0$.
Otherwise, by the separation theorem for closed
convex cones,
\begin{align*}
 C=\bigcap_{a\in C^*\cap\Sn^n}
 \{y\in\R^{n+1}:\ip{a}{y}\geq0\}.
\end{align*}

Define $\psi:\R\to[0,\infty)$ by
\begin{align*}
 \psi(s)=
 \begin{cases}
 \displaystyle\int_0^s(s-r)e^{-1/r}\dd r
 &\text{if }s>0,\\
 0&\text{if }s\leq0.
 \end{cases}
\end{align*}
Then $\psi$ is smooth, convex and nondecreasing,
and $\psi(s)=0$ if and only if $s\leq0$.

Choose a dense sequence $\{a_j\}_{j\geq1}$
in $C^*\cap\Sn^n$ and set
\begin{align*}
 V(y)=\sum_{j=1}^\infty
 2^{-j}\psi(-\ip{a_j}{y}),
 \qquad y\in\R^{n+1}.
\end{align*}
Since $|a_j|=1$, the series and all its
derivatives converge uniformly on compact sets.
Thus $V$ is smooth, nonnegative and convex.

By the density of $\{a_j\}_{j\geq1}$, we have
\begin{align*}
 V(y)=0
 &\iff \ip{a_j}{y}\geq0
       \quad\text{for all }j\geq1\\
 &\iff \ip{a}{y}\geq0
       \quad\text{for all }a\in C^*\\
 &\iff y\in C.
\end{align*}
Moreover, for every $w\in C$, we have
$\ip{a_j}{w}\geq0$ and hence
\begin{align*}
 \partial_wV(y)
 =-\sum_{j=1}^\infty 2^{-j}
 \psi'(-\ip{a_j}{y})\ip{a_j}{w}
 \leq0.
\end{align*}
This proves \eqref{eq:V}.
\end{proof}

In what follows, we fix a function $V$ as in
Lemma~\ref{lem:potential}.
The first condition in \eqref{eq:V} allows us
to apply Lemma~\ref{lem:killing} to approximate
the Dirichlet heat flow, while the second will
be used to estimate the directional derivatives
of the solution.

Let $\Pi:\Sn^{n+2}\to\overline\B$ denote the projection onto the first
$n+1$ coordinates. For a smooth function $F$ on $\overline\B$, 
\begin{equation}\label{eq:project}
 \Delta_{\Sn^{n+2}}(F\circ\Pi)=(L_{n+2}F)\circ\Pi,\qquad
 \Pi_*dV_{n+2}=2\pi\dd y,
\end{equation}
where $dy$ is Lebesgue measure on $\B$. The first identity follows from
$$\Delta_{\Sn^{n+2}}y_i=-(n+2)y_i \quad \text{and}\quad
\ip{\nabla y_i}{\nabla y_j}=\delta_{ij}-y_iy_j.$$
For the second, use the parametrization
\begin{align*}
 (y,\theta)\longmapsto
 (y,\sqrt{1-|y|^2}\cos\theta,\sqrt{1-|y|^2}\sin\theta).
\end{align*}
The two diagonal blocks of the metric have determinants
$(1-|y|^2)^{-1}$ and $1-|y|^2$, respectively, and the mixed terms
vanish.

Fix $z\in\Om$. For $m\geq1$ and $k\geq0$, set
\begin{align*}
 Z_{m,k}=\int_{\Sn^m}
 e^{k\ip{o}{X}}\dd V_m(X),
 \qquad o\in\Sn^m.
\end{align*}
By rotational invariance, $Z_{m,k}$ is
independent of the choice of $o$.
For $M>0$ and $k\geq0$, let $U=U_{M,k}$ and $U^+=U^+_{M,k}$
solve \eqref{eq:ball} with $b=n$ and $b=n+2$, respectively, and
with the same potential and initial value
\begin{equation}\label{eq:init}
 W=MV,\qquad U_0(y)=\frac{e^{k\ip{z}{y}}}{Z_{n,k}}.
\end{equation}
The parameters $M$ and $k$ serve different purposes.
Letting $M\to\infty$ imposes the Dirichlet boundary
condition, while letting $k\to\infty$ concentrates
the initial data at the pole $z$. Since $\log U_0$ is affine, Proposition~\ref{prop:log} gives
$\overline{\nabla}^2\log U\leq0$ on $\overline\B$. Set
\begin{equation}\label{eq:error}
 u=U|_{\Sn^n},\qquad a=ke^{-nt}U^+,\qquad R=\overline{\nabla}U-az.
\end{equation}
For simplicity, we omit the subscripts $M$ and $k$
when no confusion can arise.

\subsection{Comparison of the directional derivatives}

\begin{lemma}\label{lem:error}
For every $y\in\overline\B$ and $t\geq0$, we have $R(y,t)\in C^*$.
In particular, for $x\in\Om$,
\begin{equation}\label{eq:radial}
 \partial_\nu\log U(x,t)=\ip{x}{z}\frac{a(x,t)}{u(x,t)}
           +\frac{\ip{R(x,t)}{x}}{u(x,t)},\qquad \ip{R(x,t)}{x}\geq0.
\end{equation}
\end{lemma}

\begin{proof}
For a fixed $w\in C$, differentiating the equation for $U$ and
using \eqref{eq:firstcomm}, we obtain
\begin{align*}
 (\partial_t-L_{n+2}+n+MV)\partial_w U=-M(\partial_w V)U.
\end{align*}
The function $a$ solves the corresponding homogeneous equation.
Since $DU_0=kU_0z$, we have $R(\cdot,0)=0$. By \eqref{eq:V},
\begin{equation}\label{eq:R}
 (\partial_t-L_{n+2}+n+MV)\ip{R}{w}=-M(\partial_w V)U\geq0.
\end{equation}
Lemma~\ref{lem:ball} gives $\ip{R}{w}\geq0$. Taking $w=x$ and
evaluating at $x$ proves \eqref{eq:radial}.
\end{proof}

We next identify the limits of $u$ and $a$.
The factor $2\pi$ in \eqref{eq:coef} arises from
the different normalizations of the initial data
in dimensions $n$ and $n+2$.

\begin{lemma}\label{lem:limits}
As $M\to\infty$ and then $k\to\infty$, we have
\begin{equation}\label{eq:limits}
 \begin{aligned}
 u_{M,k}(x,t)&\longrightarrow\HH(z,x,t),\\
 a_{M,k}(\Pi Y,t)&\longrightarrow 2\pi e^{-nt}\Hp(\wh z,Y,t)
 \end{aligned}
\end{equation}
in $C^\infty_{\rm loc}$ on $\Om\times(0,\infty)$ and
$\Op\times(0,\infty)$, respectively.
\end{lemma}

\begin{proof}
By \eqref{eq:trace} and \eqref{eq:project}, $u$ and $U^+\circ\Pi$
solve the heat equations on $\Sn^n$ and $\Sn^{n+2}$ with potentials
$MV|_{\Sn^n}$ and $MV\circ\Pi$, respectively. The potentials vanish precisely on
$\overline\Om$ and $\overline{\Op}$. Applying Lemma~\ref{lem:killing}
for fixed $k$ gives
\begin{align*}
 \lim_{M\to\infty}u_{M,k}(x,t)
 &=\int_\Om \HH(y,x,t)\frac{e^{k\ip{z}{y}}}{Z_{n,k}}\dd V_n(y),\\
 \lim_{M\to\infty}a_{M,k}(\Pi Y,t)
 &=\frac{ke^{-nt}}{Z_{n,k}}\int_{\Op}
     \Hp(X,Y,t)e^{k\ip{\wh z}{X}}\dd V_{n+2}(X).
\end{align*}
Since $\ip{o}{X}$ attains its unique maximum
at $X=o$, for every $f\in C(\Sn^m)$, we have
\begin{align*}
 \lim_{k\to\infty}
 \frac{1}{Z_{m,k}}
 \int_{\Sn^m} f(X)e^{k\ip{o}{X}}\dd V_m(X)
 =f(o).
\end{align*}
By the second identity in \eqref{eq:project} and the divergence
theorem on $\B$,
\begin{align*}
 kZ_{n+2,k}
 =2\pi\int_\B\partial_z\big(e^{k\ip{z}{y}}\big)\dd y
 =2\pi\int_{\Sn^n}\ip{z}{y}e^{k\ip{z}{y}}\dd V_n(y).
\end{align*}
Here $\partial_z$ denotes differentiation in the constant direction $z$.
Dividing by $Z_{n,k}$ and letting $k\to\infty$, we obtain
\begin{equation}\label{eq:massratio}
 \lim_{k\to\infty}\frac{kZ_{n+2,k}}{Z_{n,k}}=2\pi.
\end{equation}
This proves the two pointwise limits in \eqref{eq:limits}. Indeed,
both poles are interior points and the Dirichlet kernels are bounded
by the corresponding heat kernels of the spheres. These bounds are
uniform for $t$ bounded away from zero, so interior parabolic estimates
give the asserted smooth convergence.
\end{proof}

\subsection{Strictness of the estimate}

Lemmas~\ref{lem:error} and \ref{lem:limits}
already give the desired non-strict inequality.
The main difficulty is to show that the
nonnegative remainder in \eqref{eq:radial}
does not vanish in the limit when $\Om$ is
a proper domain.

\begin{proposition}\label{prop:normal}
For every $z,x\in\Om$ and $t>0$,
\begin{equation}\label{eq:normalbound}
 \liminf_{k\to\infty}\liminf_{M\to\infty}
      \partial_\nu\log U_{M,k}(x,t)\geq\Bt(z,x).
\end{equation}
The inequality is strict if $\Om\ne\Sn^n$.
\end{proposition}

To prove the strict inequality, we first consider the case where
$\Om$ is proper and $\Om\ne B_{\pi/2}(z)$. Set
$\mathcal O=\B\cap\Int C$. For $y\in\mathcal O$ and $s>0$, let
\begin{align*}
 A_\infty(y,s)=2\pi e^{-ns}
 \Hp\big(\wh z,(y,\sqrt{1-|y|^2},0),s\big).
\end{align*}
Rotations of the last two coordinates preserve $\Op$ and fix $\wh z$.
Thus the value of the kernel is the same at every point of
$\Pi^{-1}(y)$. By Lemma~\ref{lem:limits}, $a_{M,k}(\cdot,s)$
converges locally smoothly to $A_\infty(\cdot,s)$ in $\mathcal O$
as $M\to\infty$ and then $k\to\infty$.

The idea is to exploit the variation of the
lifted heat kernel in a direction perpendicular
to $z$. Such a variation forces the remainder
$R$ to have positive mass on a compact subset
of $\mathcal O$.

\begin{lemma}\label{lem:transverse}
Suppose that $\Om\ne\Sn^n$ and $\Om\ne B_{\pi/2}(z)$. For each $s>0$
there is a compact set $K\subset\mathcal O$ such that
\begin{equation}\label{eq:mass}
 \liminf_{k\to\infty}\liminf_{M\to\infty}
       \int_K|R_{M,k}(y,s)|\dd y>0.
\end{equation}
\end{lemma}

\begin{proof}
Since $\Om$ is proper, separation of $C$ places $\Om$ in an open
hemisphere. As no open hemisphere properly contains another, there
exists $b\in B_{\pi/2}(z)\setminus\Om$.
The segment from $z$ to $b$ meets $\partial C$ at a point whose
inner product with $z$ is positive. Rescaling this point gives
$p\in\partial C$ with $|p|<1$ and $\ip{p}{z}>0$.

Set $q=\ip{p}{z}z$. Then $q\in\mathcal O$, $[q,p)\subset\mathcal O$
and $p-q$ is perpendicular to $z$. We have $A_\infty(q,s)>0$.
On the other hand, a supporting hyperplane to $C$ at $p$ determines
a hemisphere in $\Sn^{n+2}$ containing $\Op$ with $\Pi^{-1}(p)$ on
its boundary. By reflection, the Dirichlet heat kernel of this
hemisphere vanishes continuously on the equator. Domain monotonicity
therefore gives $A_\infty(y,s)\to0$ as $y\to p$ along $[q,p)$.

Let $e=(p-q)/|p-q|$. By the preceding argument we can choose
$\eta\in C_c^\infty(\mathcal O)$ such that
\begin{align*}
 \int_{\mathcal O}\eta\,\partial_e A_\infty(y,s)\dd y\ne0.
\end{align*}
Since $\overline{\nabla}U=az+R$ and $\ip{e}{z}=0$, commuting the mixed derivatives
of $U$ gives
\begin{align*}
 \partial_e a=\partial_z\ip{R}{e}-\partial_e\ip{R}{z}.
\end{align*}
Consequently, setting $K=\supp\eta$ and integrating by parts at time $s$,
we obtain
\begin{align*}
 \left|\int_{\mathcal O}\eta\,\partial_e a\dd y\right|
 &=\left|\int_{\mathcal O}
  \big(\ip{R}{z}\partial_e\eta-\ip{R}{e}\partial_z\eta\big)\dd y\right|\\
 &\leq 2\|\overline{\nabla}\eta\|_\infty\int_K |R(y,s)|\dd y .
\end{align*}
The left-hand side has a positive limit as $M\to\infty$ and then
$k\to\infty$. This proves \eqref{eq:mass}.
\end{proof}

\begin{proof}[Proof of Proposition~\ref{prop:normal}]
By Lemma~\ref{lem:limits}, we have
\begin{align*}
 \lim_{k\to\infty}\lim_{M\to\infty}
 \ip{x}{z}\frac{a_{M,k}(x,t)}{u_{M,k}(x,t)}
 =\Bt(z,x).
\end{align*}
Together with Lemma~\ref{lem:error}, this gives
\eqref{eq:normalbound}.

It remains to prove the strict inequality when
$\Om$ is a proper convex domain.
We distinguish two cases.

\medskip
\noindent\textit{Case 1.}
$\Om\neq B_{\pi/2}(z)$.
\nopagebreak[4]

Fix $x\in\Om$ and $t>0$, and set $s=t/2$.
Since $x\in\Int C$, there exists $\delta>0$
such that $x-\delta\overline\B\subset C$.
By Lemma~\ref{lem:error}, $R(y,\tau)\in C^*$.
It follows that
\begin{equation}\label{eq:dual}
 \ip{R(y,\tau)}{x}\geq\delta|R(y,\tau)|
 \qquad\text{for all }y\in\overline\B,\quad\tau\geq0.
\end{equation}
Indeed, whenever $R(y,\tau)\neq0$, we have
\begin{align*}
 \left\langle R(y,\tau),
 x-\delta\frac{R(y,\tau)}{|R(y,\tau)|}
 \right\rangle\geq0.
\end{align*}

To obtain a lower bound for $\ip{R(x,t)}{x}$,
define
\begin{align*}
 w(Y,\tau)=\ip{R(\Pi Y,\tau)}{x},
 \qquad Y\in\Sn^{n+2}.
\end{align*}
By \eqref{eq:dual}, $w\geq0$.
Since $V$ and $DV$ vanish in $\Int C$,
it follows from \eqref{eq:project} and
\eqref{eq:R} that
\begin{align*}
 \partial_\tau w
 =\Delta_{\Sn^{n+2}}w-nw
 \qquad\text{in }\Op\times(0,\infty).
\end{align*}

Let $\widetilde w$ be the weak solution of
\begin{align*}
 \begin{cases}
 \partial_\tau\widetilde w
 =\Delta_{\Sn^{n+2}}\widetilde w-n\widetilde w
 &\text{in }\Op\times(s,t],\\
 \widetilde w=0
 &\text{on }\partial\Op\times(s,t],\\
 \widetilde w(\cdot,s)=w(\cdot,s)
 &\text{in }\Op.
 \end{cases}
\end{align*}
Since $w\geq0$ on $\partial\Op\times(s,t]$,
the weak parabolic comparison principle gives
$\widetilde w\leq w$ in $\Op\times(s,t]$.
By the representation formula for the Dirichlet
heat equation, we obtain
\begin{align*}
 \ip{R(x,t)}{x}
 =w(\wh x,t)
 \geq\widetilde w(\wh x,t)=e^{-ns}\int_{\Op}
 \Hp(\wh x,Y,s)w(Y,s)\dd V_{n+2}(Y).
\end{align*}
Let $K\subset\mathcal O$ be the compact set
given by Lemma~\ref{lem:transverse}.
Since $\Pi^{-1}(K)$ is compactly contained in
$\Op$ and the Dirichlet heat kernel is positive,
we have
\begin{align*}
 c:=\min_{Y\in\Pi^{-1}(K)}
 \Hp(\wh x,Y,s)>0.
\end{align*}
Consequently, by \eqref{eq:dual} and
\eqref{eq:project}, we have
\begin{align}
 \ip{R(x,t)}{x}
 &\geq ce^{-ns}\int_{\Pi^{-1}(K)}
 w(Y,s)\dd V_{n+2}(Y)\notag\\
 &\geq c\delta e^{-ns}\int_{\Pi^{-1}(K)}
 |R(\Pi Y,s)|\dd V_{n+2}(Y)\notag\\
 &=2\pi c\delta e^{-ns}
 \int_K|R(y,s)|\dd y.
 \label{eq:propagate}
\end{align}
Since $c$ and $\delta$ are independent of
$M$ and $k$, Lemma~\ref{lem:transverse} yields
\begin{align*}
 \liminf_{k\to\infty}\liminf_{M\to\infty}
 \ip{R_{M,k}(x,t)}{x}>0.
\end{align*}
On the other hand, by Lemma~\ref{lem:limits},
\begin{align*}
 \lim_{k\to\infty}\lim_{M\to\infty}
 u_{M,k}(x,t)=\HH(z,x,t)>0.
\end{align*}
The strict inequality now follows from
\eqref{eq:radial}.

\medskip
\noindent\textit{Case 2.}
$\Om=B_{\pi/2}(z)$.

In this case, $\Op=B_{\pi/2}(\wh z)$ and
$C=\{y\in\R^{n+1}:\ip{y}{z}\geq0\}$.
Since $n\geq2$, we may choose a unit vector
$v\in T_x\Sn^n$ such that $\ip{v}{z}=0$.
Then both $v$ and $-v$ belong to $C$.
By Lemma~\ref{lem:error}, we have
\begin{align*}
 \ip{R}{v}=0\qquad\text{on }\overline\B.
\end{align*}
It follows from \eqref{eq:error} that
\begin{align*}
 \partial_vU=a\ip{z}{v}+\ip{R}{v}=0.
\end{align*}
Hence $D^2\log U(v,v)=0$.
Applying \eqref{eq:normal}, we obtain
\begin{align*}
 \partial_\nu\log U(x,t)
 =-\nabla_x^2\log u(x,t)(v,v).
\end{align*}
By Lemma~\ref{lem:limits}, the right-hand side
converges to
$-\nabla_x^2\log\HH(z,x,t)(v,v)$.

Set $\xi=\ip{x}{z}>0$.
By the reflection principle for the heat equation
on a hemisphere,
\begin{align*}
 \HH(z,x,t)
 =&K_n(\xi,t)-K_n(-\xi,t),\\
 \Hp(\wh z,\wh x,t)
 = &K_{n+2}(\xi,t)-K_{n+2}(-\xi,t).
\end{align*}
Since $d\xi(v)=0$ and $\nabla^2\xi(v,v)=-\xi$,
we obtain from \eqref{eq:recurrence} that
\begin{align*}
 &-\nabla_x^2\log\HH(z,x,t)(v,v)\\
=\quad &\xi\frac{d}{d\xi}
 \log\big(K_n(\xi,t)-K_n(-\xi,t)\big)\\
=\quad&2\pi e^{-nt}\xi
 \frac{K_{n+2}(\xi,t)+K_{n+2}(-\xi,t)}
 {K_n(\xi,t)-K_n(-\xi,t)}.
\end{align*}
Thus, by \eqref{eq:coef},
\begin{align*}
 \lim_{k\to\infty}\lim_{M\to\infty}
 \partial_\nu\log U_{M,k}(x,t)-\Bt(z,x)
 \frac{4\pi e^{-nt}\xi K_{n+2}(-\xi,t)}
 {K_n(\xi,t)-K_n(-\xi,t)}>0.
\end{align*}
This identity also holds at $\xi=1$ by smoothness
of the spherical heat kernel as a function of
the inner product.
\end{proof}

\section{Proofs of the main results}\label{sec:proofs}
We first prove Theorem~\ref{thm:comparison},
from which the sufficiency of the hemisphere
condition in Theorem~\ref{thm:criterion} follows.
The necessity follows from the short-time
asymptotics of the heat kernel.

\subsection{The heat kernel comparison}

\begin{proof}[Proof of Theorem~\ref{thm:comparison}]
Fix $z\in\Om$ and $t>0$. Let $U$ be given by \eqref{eq:ball} and
\eqref{eq:init} with $b=n$. Set $F=\log U(\cdot,t)$ and
$f_{M,k}=F|_{\Sn^n}$. By Proposition~\ref{prop:log}, $F$ is concave
on $\overline\B$. Hence, for $x,y\in\Om$,
\begin{align}\label{eq:beforeS}
 f_{M,k}(y)-f_{M,k}(x)\le \ip{\overline{\nabla}F(x)}{y-x}=\ip{\nabla f_{M,k}(x)}{y}-(1-\ip{x}{y})\partial_\nu F(x).
\end{align}
Here we used $\overline{\nabla}F(x)=\nabla f_{M,k}(x)+\partial_\nu F(x)x$.
For any unit vector $v\in T_x\Sn^n$, \eqref{eq:normal} gives
\begin{equation}\label{eq:beforeH}
 \nabla^2 f_{M,k}(x)(v,v)
 =\overline{\nabla}^2F(x)(v,v)-\partial_\nu F(x)\leq-\partial_\nu F(x).
\end{equation}
By Lemma~\ref{lem:limits}, $f_{M,k}$ converges locally smoothly to
$f=\log\HH(z,\cdot,t)$ as $M\to\infty$ and then $k\to\infty$.
Taking these limits in \eqref{eq:beforeS} and \eqref{eq:beforeH}
and applying Proposition~\ref{prop:normal} gives \eqref{eq:support}
and \eqref{eq:hessian}. If $\Om$ is proper, \eqref{eq:normalbound}
is strict. Since $1-\ip{x}{y}>0$ for $x\ne y$, both strict
inequalities follow.
\end{proof}

\begin{proof}[Proof of Corollary~\ref{cor:two}]
Applying \eqref{eq:support} to $(p,q)$ and $(q,p)$ and adding, we obtain
\begin{align*}
 (1-\ip{p}{q})\big(\Bt(z,p)+\Bt(z,q)\big)
 \leq\ip{\nabla f(p)}{q}+\ip{\nabla f(q)}{p}.
\end{align*}
Since
\begin{align*}
 q=\cos(2s)p+\sin(2s)\dot\gamma(-s),
\end{align*}
and
\begin{align*}
 p=\cos(2s)q-\sin(2s)\dot\gamma(s),
\end{align*}
the result follows by dividing by $\sin(2s)>0$ and using
$(1-\cos(2s))/\sin(2s)=\tan s$. Strictness follows from
Theorem~\ref{thm:comparison}.
\end{proof}

\subsection{Proof of Theorem~\ref{thm:criterion} and sharpness of the Hessian estimate}

We recall the following short-time asymptotics, which will be used both to prove the necessity of the hemisphere condition and to establish
the sharpness of \eqref{eq:hessian}. For $z,x$ in a convex domain $G\subseteq\Sn^m$ with
$0<r=d(z,x)<\pi$, we have
\begin{equation}\label{eq:short}
 H_G(z,x,t)=(4\pi t)^{-m/2}e^{-r^2/(4t)}
 \left(\frac{r}{\sin r}\right)^{(m-1)/2}\big(1+O(t)\big)
\end{equation}
as $t\to 0$, and
\begin{equation}\label{eq:shortH}
 \lim_{t\to 0}2t\,\nabla_x^2\log H_G(z,x,t)
              =-\frac12\nabla_x^2r^2.
\end{equation}
These follow from the localized heat kernel expansion and the
asymptotics of its logarithmic derivatives due to Neel and Sacchelli
\cite{NS26}. The leading coefficient in \eqref{eq:short} is the inverse
square root of the volume density in normal coordinates.

Indeed, the unique minimizing arc from $z$ to $x$ lies in $G$ and
contains no conjugate points. If $G\ne\Sn^m$, then
\begin{align*}
 \min_{p\in\partial G}\big(d(z,p)+d(p,x)\big)>d(z,x),
\end{align*}
since equality would put $p$ on this arc. Thus, for some $\eps>0$,
the set $\{y\in G:d(z,y)+d(y,x)<d(z,x)+\eps\}$ has compact closure
in $G$. By continuity of the distance function and compactness
of $\partial G$, the same conclusion holds uniformly
for all pairs $(z',x')$ sufficiently close to $(z,x)$. This verifies the weak
localization condition in \cite{NS26} for the symmetric Laplacian.

\begin{proof}[Proof of Theorem~\ref{thm:criterion}]
If $\Om\subseteq B_{\pi/2}(z)$, then $\cos d(z,x)>0$ for every
$x\in\Om$. Since both heat kernels in \eqref{eq:coef} are positive,
\eqref{eq:hessian} gives $\nabla_x^2\log\HH(z,x,t)<0$ for all $t>0$.

Conversely, if $\Om$ is not contained in $B_{\pi/2}(z)$, the openness
of $\Om$ gives $x\in\Om$ with $\pi/2<r=d(z,x)<\pi$. Choose a unit
vector $v\in T_x\Sn^n$ orthogonal to $\nabla r$. By
\eqref{eq:shortH} and \eqref{eq:dist},
\begin{equation}\label{eq:obstruction}
 \lim_{t\to 0}2t\,\nabla_x^2\log\HH(z,x,t)(v,v)=-r\cot r>0.
\end{equation}
Thus log-concavity fails for all sufficiently small $t>0$.

If $\diam\Om\leq\pi/2$, two points of $\Om$ cannot be at distance
$\pi/2$, since the arc joining them could be extended slightly in
$\Om$. Hence $\Om\subseteq B_{\pi/2}(z)$ for every $z\in\Om$.
Conversely, if this inclusion holds for every $z\in\Om$, then taking
the supremum of the pairwise distances gives $\diam\Om\leq\pi/2$.
\end{proof}

\begin{proposition}\label{prop:sharp}
Let $z,x\in\Om$ with $0<r=d(z,x)<\pi$. For every unit vector
$v\in T_x\Sn^n$ perpendicular to $\nabla r$, we have
\begin{equation}\label{eq:sharp}
 \lim_{t\to 0}2t\,\Bt(z,x)
 =\lim_{t\to 0}\big(-2t\,\nabla_x^2\log\HH(z,x,t)(v,v)\big)
 =r\cot r.
\end{equation}
If $\Om=\Sn^n$, equality holds in \eqref{eq:hessian} in each such
direction for every $t>0$.
\end{proposition}

\begin{proof}
Since $d(\wh z,\wh x)=d(z,x)$, applying \eqref{eq:short} in dimensions
$n+2$ and $n$ gives
\begin{align*}
 \frac{\Hp(\wh z,\wh x,t)}{\HH(z,x,t)}
 =\frac{1}{4\pi t}\frac{r}{\sin r}\big(1+O(t)\big).
\end{align*}
Now \eqref{eq:sharp} follows from \eqref{eq:coef}, \eqref{eq:shortH}
and \eqref{eq:dist}. On $\Sn^n$, use \eqref{eq:free} and $\ip{v}{z}=0$.
\end{proof}

\begin{remark}
Since $r\cot r>0$ for $0<r<\pi/2$, 
\eqref{eq:sharp} shows that the factor $2\pi$ 
in \eqref{eq:coef} cannot be increased in 
\eqref{eq:hessian}, even for smooth strictly 
convex domains of diameter less than $\pi/2$.
The estimate is asymptotically sharp in directions
orthogonal to $\nabla r$ as $t\to 0$.
\end{remark}

\subsection{Proof of Theorem~\ref{thm:survive}}

The approximation argument in Section~\ref{sec:derivative}
gives log-concavity for constant initial data.
To obtain strict log-concavity, we use the following
lemma.

\begin{lemma}\label{lem:strict}
Let $u$ be a positive solution of the heat equation in
$\Om\times(0,\infty)$. If $u_t<0$ and $\nabla^2\log u\leq0$, then
$\nabla^2\log u<0$ in $\Om\times(0,\infty)$.
\end{lemma}

\begin{proof}
Set $h=\log u$ and $T=\nabla^2 h$. Commuting covariant derivatives
on the unit sphere gives
\begin{align*}
 \Delta T=\nabla^2\Delta h+2nT-2(\Delta h)g,
\end{align*}
and
\begin{align*}
\nabla^2|\nabla h|^2
   =2T^2+2\nabla_{\nabla h}T+2|\nabla h|^2g-2dh\otimes dh,
\end{align*}
where $\Delta$ on tensors is the rough Laplacian and
$(T^2)_{ij}=T_{ik}T^k{}_j$. Since $h_t=\Delta h+|\nabla h|^2$,
we obtain
\begin{equation}\label{eq:tensor}
 (\partial_t-\Delta-2\nabla_{\nabla h})T
      =2T^2-2nT+2h_tg-2dh\otimes dh.
\end{equation}
Suppose $T(v,v)=0$ for some unit vector $v$ at an interior space-time
point. Since $T\leq0$, we have $T(v,\cdot)=0$ there. Extend $v$ locally,
independently of time, so that $\nabla v=0$ at the point. Then
$T(v,v)$ attains a local maximum there and all terms involving
derivatives of $v$ vanish at the point. Evaluating \eqref{eq:tensor}
in the direction $v$ gives
\begin{align*}
 0\leq 2h_t-2\big(dh(v)\big)^2<0,
\end{align*}
a contradiction.
\end{proof}

\begin{proof}[Proof of Theorem~\ref{thm:survive}]
Take $k=0$ in \eqref{eq:init}. Then
$U_0=1/|\Sn^n|$ and $a=0$.
By Lemma~\ref{lem:error}, we have
$\partial_\nu\log U_{M,0}(x,t)\geq0$
for every $x\in\Om$ and $t>0$.
Together with Proposition~\ref{prop:log}
and \eqref{eq:normal}, this gives
\begin{align*}
 \nabla_x^2\log u_{M,0}(x,t)\leq0.
\end{align*}
By Lemma~\ref{lem:killing},
$|\Sn^n|u_{M,0}$ converges locally smoothly
to $S$ as $M\to\infty$.
Consequently, $\nabla_x^2\log S\leq0$.

It remains to show that $S_t<0$.
Differentiating the equation for $U_{M,0}$
with respect to $t$, we obtain
\begin{align*}
 (\partial_t-L_n+MV)\partial_tU_{M,0}=0.
\end{align*}
Since
\begin{align*}
 \partial_tU_{M,0}(\cdot,0)
 =-\frac{MV}{|\Sn^n|}\leq0,
\end{align*}
Lemma~\ref{lem:ball} gives
$\partial_tU_{M,0}\leq0$.
Restricting to $\Om$ and letting $M\to\infty$,
we obtain $S_t\leq0$.

Since $(\partial_t-\Delta)S_t=0$, the strong
maximum principle implies that if $S_t$ vanishes
at some $(x_0,t_0)\in\Om\times(0,\infty)$,
then $S_t\equiv0$ in $\Om\times(0,t_0]$.
The initial condition then gives $S\equiv1$
in $\Om\times(0,t_0]$, contradicting the
homogeneous Dirichlet boundary condition.
Hence $S_t<0$, and the conclusion follows
from Lemma~\ref{lem:strict}.
\end{proof}
As a consequence of Theorem~\ref{thm:survive},
we recover the log-concavity of the first
Dirichlet eigenfunction \cite{HW20,LW87,SWW19}.
Since strict log-concavity may be lost under
smooth convergence, we apply Lemma~\ref{lem:strict}
once more.

\begin{corollary}\label{cor:first}
Let $\vp_1$ be a positive first Dirichlet eigenfunction on a proper
convex domain $\Om\subset\Sn^n$. Then $\nabla^2\log\vp_1<0$ in $\Om$.
\end{corollary}

\begin{proof}
Normalize $\vp_1$ in $L^2(\Om)$ and denote its eigenvalue by
$\lambda_1>0$. Extension by zero to $\Sn^n$ gives the compact
embedding $H_0^1(\Om)\hookrightarrow L^2(\Om)$, and positivity of
the heat kernel implies simplicity of $\lambda_1$. By the spectral
theorem and interior parabolic estimates,
\begin{align*}
 e^{\lambda_1t}S(\cdot,t)\longrightarrow
       \left(\int_\Om\vp_1\dd V_n\right)\vp_1
 \qquad\text{in }C^\infty_{\rm loc}(\Om)\quad\text{as }t\to\infty.
\end{align*}
Theorem~\ref{thm:survive} gives $\nabla^2\log\vp_1\leq0$. Applying
Lemma~\ref{lem:strict} to $u(x,t)=e^{-\lambda_1t}\vp_1(x)$ proves
the strict inequality.
\end{proof}

\section*{Declaration on the Use of AI.}
The authors began investigating this problem two years ago, and
the core mathematical results and proofs presented in this paper are the original contributions of the authors. OpenAI's ChatGPT was used  to assist in polishing and revising the manuscript. The authors take full responsibility for all mathematical arguments.

\bibliographystyle{plain}
\bibliography{ref}

\end{document}